\documentclass[11pt,a4paper]{amsart}

\usepackage[T1]{fontenc}
\usepackage[utf8]{inputenc}
\usepackage{lmodern}
\usepackage{amsmath,amssymb,amsthm,mathtools}
\usepackage{microtype}
\usepackage[margin=29mm]{geometry}
\usepackage{hyperref}
\hypersetup{hidelinks,pdftitle={Lipschitz-inner derivations and equivariant liftings}}

\newcommand{\R}{\mathbb R}
\newcommand{\C}{\mathbb C}
\newcommand{\K}{\mathbb K}
\newcommand{\N}{\mathbb N}
\newcommand{\F}{\mathbb F}
\newcommand{\B}{\mathcal B}
\newcommand{\Lip}{\operatorname{Lip}}
\newcommand{\Lipzero}{\operatorname{Lip}_0}
\newcommand{\Isom}{\operatorname{Isom}}
\newcommand{\norm}[1]{\lVert #1\rVert}
\newcommand{\ip}[2]{\langle #1,#2\rangle}
\DeclareMathOperator{\Rea}{Re}

\newtheorem{theorem}{Theorem}[section]
\newtheorem{proposition}[theorem]{Proposition}
\newtheorem{lemma}[theorem]{Lemma}
\newtheorem{corollary}[theorem]{Corollary}
\theoremstyle{remark}

\numberwithin{equation}{section}
\title{Lipschitz-inner derivations and equivariant liftings}



\author[Samir Hamad]{Samir Hamad}
\address{Mathematisches Seminar, Christian-Albrechts-Universit\"at zu Kiel, Kiel, Germany}
\email{hamad@math.uni-kiel.de}
\date{23 November 2026}

\begin{document}

\begin{abstract}
Every bounded operator cocycle for the regular representation on
$\ell_p(\Gamma;E)$, where $\Gamma$ is countable, $1\le p<\infty$,
and $E$ is a real or complex
Banach space, admits an explicit homogeneous Lipschitz implementer with
constant at most $(1+2p)$ times the cocycle bound. For Hilbertian
$\ell_2$-sums the constant improves to $3$, and the implementer is
real-analytic away from zero. Applied to a classical tree cocycle, this
produces bounded Lipschitz-inner derivations which are not inner on
$\ell_p(\F_\infty)$ for $1<p<\infty$, including a separable Hilbert
space. A quantitative scalarization argument then excludes equivariant
projections from $\Lipzero(X)$ onto $X^*$ for real $X=\ell_p$ or
$L_p[0,1]$, $1<p<\infty$, and gives a uniform positive lower bound for
the equivariance defect on $\ell_p$. Real $\ell_1$ admits an explicit
equivariant isometric lifting. On atomless $X=L_1[0,1]$, no bounded
projection from $\Lipzero(X)$ onto $X^*$ is equivariant under all
positive surjective linear isometries.
\end{abstract}

\maketitle

\section{Introduction}

Let $U\colon\Gamma\to\Isom(X)$ be a representation of a discrete group
on a Banach space $X$ over $\K\in\{\R,\C\}$. A bounded operator cocycle is
a map $D\colon\Gamma\to\B(X)$ satisfying
\begin{equation}\label{eq:cocycle}
 D(gh)=D(g)+U_gD(h)U_g^{-1},
 \qquad M:=\sup_g\norm{D(g)}<\infty.
\end{equation}
It is \emph{inner} if $D(g)=A-U_gAU_g^{-1}$ for some $A\in\B(X)$,
and \emph{Lipschitz-inner} if the same identity holds for a
$\K$-homogeneous Lipschitz map $A\colon X\to X$. The correspondence $d(g)=D(g)U_g$ identifies bounded operator
cocycles with bounded derivations satisfying
\[
 d(gh)=d(g)U_h+U_gd(h).
\]
Under this correspondence,
\[
 D(g)=A-U_gAU_g^{-1}
 \quad\Longleftrightarrow\quad
 d(g)=AU_g-U_gA.
\]
Thus $d$ is inner if the latter identity holds for every $g\in\Gamma$
with a single $A\in\B(X)$, and Lipschitz-inner if it holds with a
single $\K$-homogeneous Lipschitz map $A\colon X\to X$. Here $\Isom(X)$
always means the group of surjective linear isometries, and
$\K$-homogeneity means $A(\alpha x)=\alpha A(x)$ for $\alpha\in\K$.

Ferenczi and Rosendal~\cite{FR} asked whether every Lipschitz-inner
bounded derivation on a Hilbert space is inner
(see also \cite[Problem~3.5]{CFR}). We approach this question by
giving an explicit formula for a Lipschitz implementer. Let $\Gamma$
be a countable group, let $E$ be a Banach space over $\K$, and let
$1\le p<\infty$. Given a bounded operator cocycle $D$ for the regular
representation on $X=\ell_p(\Gamma;E)$, set $\Psi(0)=0$ and define
\[
 \Psi(x)=\sum_{g\in\Gamma}
 \frac{\norm{x(g)}_E^p}{\norm{x}_p^p}\,D(g)x
 \qquad (x\ne0).
\]
Theorem~\ref{thm:implementation} shows that $\Psi$ is $\K$-homogeneous
and Lipschitz and satisfies
$D(h)=\Psi-U_h\Psi U_h^{-1}$ for every $h\in\Gamma$.

We apply this formula to the classical tree cocycle $D_p$ on
$\ell_p(\F_\infty;\K)$. The finite-path description of Pytlik and
Szwarc gives $\sup_{g\in\F_\infty}\norm{D_p(g)}\le 2$ for every
$1\le p<\infty$ \cite[Section~2.2, Lemma~1 and proof of Lemma~2]{PS}.
For every $1<p<\infty$, our formula gives a homogeneous Lipschitz
implementer for $D_p$, while Lemma~\ref{lem:separation} rules out a
bounded linear implementer. Hence the associated derivation
$d_p(g)=D_p(g)U_g$ is Lipschitz-inner but not inner throughout this
range. In the Hilbert space case $p=2$, Ozawa had already observed
that $d_2$ is not inner \cite[p.~4, proof of Theorem~1.5]{Ozawa}.
The Lipschitz implementer constructed above therefore gives a
counterexample to the implication asked about by Ferenczi and Rosendal.

For a real Banach space $X$, let $\Lipzero(X)$ denote the space of
real-valued Lipschitz functions on $X$ vanishing at zero, with norm
$\Lip(f)$. We identify $X^*$ with its canonical subspace of linear
functions. Every $X$ admits a bounded projection
$P\colon\Lipzero(X)\to X^*$ by \cite[Fact~8]{FKP}. Given a subgroup
$G\le\Isom(X)$, we ask whether $P$ can be chosen to satisfy
\[
 P(f\circ V^{-1})=(Pf)\circ V^{-1}
 \qquad(f\in\Lipzero(X),\ V\in G).
\]

The tree cocycle gives an obstruction to such a choice. Let
$X=\ell_p(\F_\infty;\R)$ with $1<p<\infty$, and let $U$ be the
regular representation. Suppose that $P$ were equivariant under
$U(\F_\infty)$. By Lemma~\ref{lem:scalarization}, applying the
scalarization map $\mathcal L_P$ to the Lipschitz implementer $\Psi_p$
would give a bounded linear operator $A=\mathcal L_P(\Psi_p)$.
Since $\mathcal L_P$ fixes bounded linear operators and commutes with
conjugation by $U_g$, the identity
$D_p(g)=\Psi_p-U_g\Psi_p U_g^{-1}$ would give
\[
 D_p(g)=A-U_gAU_g^{-1}
 \qquad(g\in\F_\infty).
\]
Thus $A$ would be a bounded linear implementer for the tree cocycle,
contradicting Lemma~\ref{lem:separation}.

Theorem~\ref{thm:projection} makes this obstruction quantitative by
giving a uniform positive lower bound for the equivariance defect on
$\ell_p$. It also rules out projections equivariant under the full
linear isometry group for both real $\ell_p$ and real $L_p[0,1]$,
$1<p<\infty$. This answers \cite[Question~31]{FKP} in this range
and supplies examples for their Question~12. The second part of \cite[Question~27]{FKP} asks whether a space with
a symmetric basis admits a linear lifting equivariant under all signs
and permutations of its basis vectors. Here a lifting of $X$ is a bounded linear map
$T\colon X\to\mathcal F(X)$ such that $\beta_X T=I_X$, where
$\mathcal F(X)$ is the Lipschitz-free space over $X$. The barycenter
map $\beta_X\colon\mathcal F(X)\to X$ is determined by
$\beta_X(\delta_X(x))=x$, where $\delta_X(x)$ denotes the evaluation
functional at $x$, given by
$\langle\delta_X(x),f\rangle=f(x)$ for every $f\in\Lipzero(X)$.
Each linear isometry $V$ of $X$ induces an isometry $\widetilde V$ of
$\mathcal F(X)$ by $\widetilde V\delta_X(x)=\delta_X(Vx)$. Equivariance
of the lifting means that $T(Vx)=\widetilde V(Tx)$ for every $x\in X$.

Take $X=\ell_p(\F_\infty;\R)$, $1<p<\infty$, with its standard
symmetric basis. Suppose that such a lifting $T$ were equivariant
under all signed permutations. Its adjoint
$T^*\colon\Lipzero(X)\to X^*$ would be a projection onto $X^*$:
indeed, $\beta_X^*$ is the canonical inclusion of $X^*$ into
$\Lipzero(X)$, and $T^*\beta_X^*=(\beta_XT)^*=I_{X^*}$.
Taking adjoints also preserves equivariance
\cite[Observation~11]{FKP}. In particular, $T^*$ would be equivariant
under every regular translation $U_g$, since $U_g$ permutes the basis
vectors by $U_g e_h=e_{gh}$. Theorem~\ref{thm:projection} rules out
precisely such a projection. Thus $\ell_p$ gives a negative answer
to the second part of Question~27. In Section~\ref{sec:endpoint}, we construct an isometric linear lifting
on real $\ell_1$ that is equivariant under its full linear isometry
group. For real $X=L_1[0,1]$, we show that no bounded projection from
$\Lipzero(X)$ onto $X^*$ is equivariant under all positive surjective
linear isometries of $X$.

\section{One implementation theorem for regular representations}
\label{sec:implementation}

\begin{theorem}\label{thm:implementation}
Let $\Gamma$ be a countable group, let $E$ be a Banach space over
$\K\in\{\R,\C\}$, and let $1\le p<\infty$. On
$X=\ell_p(\Gamma;E)$ let
\[
 (U_hx)(g)=x(h^{-1}g).
\]
For every bounded operator cocycle $D$ satisfying~\eqref{eq:cocycle},
the formula
\begin{equation}\label{eq:implementer}
 \Psi(x)=\sum_{g\in\Gamma}
       \frac{\norm{x(g)}_E^p}{\norm{x}_p^p}D(g)x
 \quad(x\ne0),\qquad \Psi(0)=0,
\end{equation}
defines a $\K$-homogeneous Lipschitz map with
\begin{equation}\label{eq:implementation-bounds}
 \norm{\Psi(x)}\le M\norm{x},
 \qquad \Lip(\Psi)\le(1+2p)M,
 \qquad D(h)=\Psi-U_h\Psi U_h^{-1}.
\end{equation}
If $p=2$ and $E$ is a Hilbert space, then $\Lip(\Psi)\le3M$ and
$\Psi$ is real-analytic on $X\setminus\{0\}$, also when $\K=\C$.
\end{theorem}

\begin{proof}
For $x\ne0$ put $w_x(g)=\norm{x(g)}_E^p/\norm{x}_p^p$.
These weights are nonnegative and sum to one, so the series defining
$\Psi$ converges absolutely and $\norm{\Psi(x)}\le M\norm{x}$.
The identities
\[
 w_{\alpha x}=w_x\quad(\alpha\ne0),
 \qquad w_{U_hx}(g)=w_x(h^{-1}g)
\]
give homogeneity and, using~\eqref{eq:cocycle},
\begin{align*}
 \Psi(U_hx)
 &=\sum_k w_x(k)D(hk)U_hx\\
 &=D(h)U_hx+U_h\sum_k w_x(k)D(k)x
 =D(h)U_hx+U_h\Psi(x).
\end{align*}
This is the implementation identity.

Let $1<p<\infty$ and let $u,v\in X=\ell_p(\Gamma;E)$ be unit vectors.
For $g\in\Gamma$ and $t\in[0,1]$, set
\[
 a_g=\norm{u(g)}_E,\qquad b_g=\norm{v(g)}_E,\qquad
 c_g(t)=(1-t)b_g+ta_g,\qquad q=\frac{p}{p-1}.
\]
Write $a=(a_g)_g$, $b=(b_g)_g$ and $c(t)=(c_g(t))_g$.
Then $w_u(g)=a_g^p$, $w_v(g)=b_g^p$ and
$\norm{a}_p=\norm{b}_p=1$. In particular,
\[
 \norm{c(t)}_p\le (1-t)\norm{b}_p+t\norm{a}_p=1.
\]
Since $c_g(t)\ge0$ and $c_g'(t)=a_g-b_g$, the fundamental theorem
of calculus gives
\[
 |a_g^p-b_g^p|
 =p\,|a_g-b_g|\int_0^1 c_g(t)^{p-1}\,dt.
\]
Hence, using $(p-1)q=p$, we obtain
\begin{align}
 \norm{w_u-w_v}_1
 &=\sum_{g\in\Gamma}|a_g^p-b_g^p| \notag\\
 &=p\int_0^1\sum_{g\in\Gamma}
       |a_g-b_g|\,c_g(t)^{p-1}\,dt
       \qquad\text{(Tonelli)} \notag\\
 &\le p\int_0^1
       \Bigl(\sum_g|a_g-b_g|^p\Bigr)^{1/p}
       \Bigl(\sum_g c_g(t)^{(p-1)q}\Bigr)^{1/q}\,dt
       \qquad\text{(H\"older)} \notag\\
 &=p\norm{a-b}_p\int_0^1\norm{c(t)}_p^{p-1}\,dt \notag\\
 &\le p\norm{a-b}_p \notag\\
 &\le p\Bigl(\sum_g\norm{u(g)-v(g)}_E^p\Bigr)^{1/p}
       \qquad\text{(reverse triangle inequality)} \notag\\
 &=p\norm{u-v}_X.
 \label{eq:weight-bound}
\end{align}
For $p=1$ the
same estimate is the reverse triangle inequality.

Given $x,y\ne0$, assume $r=\norm{x}\ge s=\norm{y}$ and put
$u=x/r$, $v=y/s$. Then
\[
 s\norm{u-v}\le\norm{x-y}+(r-s)\le2\norm{x-y}.
\]
Splitting the difference into two absolutely convergent series yields
\begin{align}
 \norm{\Psi(x)-\Psi(y)}
 &\le\Bigl\|\sum_g w_x(g)D(g)(x-y)\Bigr\|
      +\Bigl\|\sum_g(w_x(g)-w_y(g))D(g)y\Bigr\|\notag\\
 &\le M\norm{x-y}+Ms\norm{w_x-w_y}_1
 \le(1+2p)M\norm{x-y}.
 \label{eq:lipschitz-estimate}
\end{align}
The growth bound handles pairs containing zero.

If $p=2$ and $E$ is Hilbert, the identity
\[
 \norm{x-y}^2=(r-s)^2+rs\norm{u-v}^2
\]
improves the normalization estimate to
$s\norm{u-v}\le\norm{x-y}$, giving $3M$ in
\eqref{eq:lipschitz-estimate}. For analyticity, the map
\[
 T(u,v,z)=\sum_g\Rea\ip{u(g)}{v(g)}_E D(g)z
\]
is continuous and real trilinear, since
$\norm{T(u,v,z)}\le M\norm{u}\norm{v}\norm{z}$.
Thus $Q(x)=T(x,x,x)$ is a continuous real cubic polynomial and
$\Psi(x)=Q(x)/\norm{x}^2$ for $x\ne0$. The denominator is a
strictly positive real quadratic polynomial there, which proves the
last assertion.
\end{proof}

\section{The classical tree cocycle and quantitative separation}
\label{sec:tree}

Let $\Gamma=\F(a_1,a_2,\ldots)$ and
$X_p=\ell_p(\Gamma;\K)$, $1\le p<\infty$. In the Cayley tree
with edges $\{v,va_n^{\pm1}\}$, let $p_r(v)$ be the neighbor of
$v\ne r$ towards the root $r$. Set
\begin{equation}\label{eq:root}
 (R_rx)(v)=
 \begin{cases}
 x(p_r(v)),&v\ne r,\\
 0,&v=r,
 \end{cases}
 \qquad D_p(g)=R_e-R_g.
\end{equation}
Here $R_r$ takes values in $\ell_\infty(\Gamma;\K)$; it need not take
values in $X_p$. Only its differences are operators on $X_p$.

Fix $g\ne e$, and let $v_0=e,v_1,\ldots,v_m=g$ be the vertices of
the unique path from $e$ to $g$. In our notation, the finite-path
description of Pytlik and Szwarc
\cite[Section~2.2, Lemma~1 and proof of Lemma~2]{PS} takes the form
\begin{equation}\label{eq:path}
 (D_p(g)x)(v_j)=
 \begin{cases}
  -x(v_1),                & j=0,\\
  x(v_{j-1})-x(v_{j+1}),  & 0<j<m,\\
  x(v_{m-1}),             & j=m.
 \end{cases}
\end{equation}
If $v$ lies off this path, the paths from $v$ to $e$ and from $v$
to $g$ have the same first edge. Thus $p_e(v)=p_g(v)$ and
$(D_p(g)x)(v)=0$. It follows that the range of $D_p(g)$ is contained
in $\operatorname{span}\{\delta_{v_0},\ldots,\delta_{v_m}\}$, so
$D_p(g)$ has finite rank. On the path, \eqref{eq:path} expresses
$D_p(g)$ as the difference of the two shifts along the path, each of
norm at most one. Hence $\norm{D_p(g)}\le 2$ for every $1\le p<\infty$.
The same bound holds for $g=e$, since $D_p(e)=0$.

Left translation by $g$ carries the path from $v$ to $r$ onto the
path from $gv$ to $gr$. Consequently, $U_gR_rU_g^{-1}=R_{gr}$ as
maps into $\ell_\infty(\Gamma;\K)$, and
\[
 D_p(gh)
 =(R_e-R_g)+(R_g-R_{gh})
 =D_p(g)+U_gD_p(h)U_g^{-1}.
\]
To compare conventions, the parent operator $P$ in~\cite{PS} is the
matrix transpose of $R_e$. The sum $P+R_e$ is the adjacency matrix
of the Cayley tree. Since left translations preserve adjacency,
$U_g(P+R_e)U_g^{-1}=P+R_e$ on finitely supported vectors.
Rearranging and using $U_gR_eU_g^{-1}=R_g$ gives
\[
 D_p(g)=R_e-R_g=-(P-U_gPU_g^{-1}).
\]

In the Hilbert space case $p=2$, the noninnerness of $D_2$ is
classical. Ozawa explicitly observes that the associated derivation
$d_2(g)=D_2(g)U_g$ is not inner
\cite[p.~4, proof of Theorem~1.5]{Ozawa}. This also follows from
Pytlik and Szwarc's observation that the indicator $\chi_1$ of the
words of length one in $\F_\infty$ lies outside the Fourier--Stieltjes
algebra $B(\F_\infty)$ \cite[Section~3.3, Remark~(1)]{PS}. Indeed,
for $g\ne e$, we have $U_g\delta_e=\delta_g$, so the first line of
\eqref{eq:path} gives
\[
 (d_2(g)\delta_e)(e)
 =(D_2(g)\delta_g)(e)
 =-\delta_g(v_1)
 =-\chi_1(g).
\]
The same identity holds at $g=e$, where both sides vanish. If $D_2$
were inner, we would have $d_2(g)=AU_g-U_gA$ for some bounded linear
operator $A$. The function $g\mapsto(d_2(g)\delta_e)(e)$ would then
be a difference of two matrix coefficients of the regular
representation and would therefore belong to $B(\F_\infty)$,
a contradiction.

For the projection estimate in Section~\ref{sec:projections}, we need
the following quantitative separation from inner cocycles for every
$1<p<\infty$.

\begin{lemma}\label{lem:separation}
Let $1<p<\infty$ and $A\in\B(X_p)$. Then
\begin{equation}\label{eq:separation}
 \liminf_{n\to\infty}
 \norm{D_p(a_n)-A+U_{a_n}AU_{a_n}^{-1}}\ge1.
\end{equation}
In particular, $D_p$ is not inner over either scalar field.
\end{lemma}

\begin{proof}
For $w\in\Gamma$, let $\delta_w$ be the unit vector supported at $w$.
For a bounded operator $B$ on $X_p=\ell_p(\Gamma;\K)$, write
$B_{v,w}=(B\delta_w)(v)$. Each such matrix entry gives a lower
bound on the operator norm, since
\[
 |B_{v,w}|\le \norm{B\delta_w}_p
 \le \norm{B}\,\norm{\delta_w}_p=\norm{B}.
\]
We apply this inequality to
$B_n=D_p(a_n)-A+U_{a_n}AU_{a_n}^{-1}$, using the column indexed
by the identity $e$ and the row indexed by $a_n$.

The path from $e$ to the generator $a_n$ consists of a single edge.
With root $e$, the parent of $a_n$ is $e$, so
$(R_e\delta_e)(a_n)=\delta_e(e)=1$. With root $a_n$, the defining
value of $R_{a_n}\delta_e$ at the root is zero. Hence
\[
 (D_p(a_n)\delta_e)(a_n)
 =(R_e\delta_e)(a_n)-(R_{a_n}\delta_e)(a_n)=1.
\]
We compute the same entry of the conjugated operator:
\[
 (U_{a_n}AU_{a_n}^{-1}\delta_e)(a_n)
 =(U_{a_n}A\delta_{a_n^{-1}})(a_n)
 =(A\delta_{a_n^{-1}})(e)
 =A_{e,a_n^{-1}}.
\]
Combining the three terms gives
\[
 (B_n)_{a_n,e}=1-A_{a_n,e}+A_{e,a_n^{-1}}.
\]

We now show that both entries of $A$ on the right tend to zero.
For the first one, the column $A\delta_e$ belongs to $\ell_p(\Gamma)$.
Since the $a_n$ are distinct,
\[
 \sum_{n=1}^{\infty}|A_{a_n,e}|^p
 =\sum_{n=1}^{\infty}|(A\delta_e)(a_n)|^p
 \le \norm{A\delta_e}_p^p<\infty.
\]
It follows that $A_{a_n,e}\to0$.

For the second one, define the linear functional
$\varphi(x)=(Ax)(e)$. It is bounded because
$|\varphi(x)|\le\norm{Ax}_p\le\norm{A}\norm{x}_p$.
Put $q=p/(p-1)$. By $\ell_p$--$\ell_q$ duality, the coefficient
sequence $(\varphi(\delta_w))_{w\in\Gamma}=(A_{e,w})_{w\in\Gamma}$
belongs to $\ell_q(\Gamma)$. The inverse generators $a_n^{-1}$ are
also distinct, so
\[
 \sum_{n=1}^{\infty}|A_{e,a_n^{-1}}|^q
 \le\sum_{w\in\Gamma}|A_{e,w}|^q<\infty.
\]
As $q<\infty$, this gives $A_{e,a_n^{-1}}\to0$.

Consequently $(B_n)_{a_n,e}\to1$, and the matrix-entry bound yields
\[
 \liminf_{n\to\infty}\norm{B_n}
 \ge \lim_{n\to\infty}|(B_n)_{a_n,e}|=1.
\]
Finally, if $D_p$ were inner, there would be a single
$A\in\B(X_p)$ such that $D_p(g)=A-U_gAU_g^{-1}$ for every
$g\in\Gamma$. Taking $g=a_n$ would then give $B_n=0$ for every $n$,
contradicting \eqref{eq:separation}. The argument applies over both
$\mathbb R$ and $\mathbb C$.
\end{proof}

For the scalar spaces put
\begin{equation}\label{eq:cp}
 c_p=
 \begin{cases}
 3,&p=2,\\
 1+2p,&p\ne2.
 \end{cases}
\end{equation}

\begin{corollary}\label{cor:derivation}
For every $1<p<\infty$ and $\K\in\{\R,\C\}$, the regular
representation on $\ell_p(\F_\infty;\K)$ admits a bounded derivation
$d_p$ which is Lipschitz-inner but not inner. Specifically,
\[
 d_p(g)=D_p(g)U_g=\Psi_pU_g-U_g\Psi_p,
 \qquad \sup_g\norm{d_p(g)}\le2,
 \qquad \Lip(\Psi_p)\le2c_p,
\]
where $\Psi_p$ is given by~\eqref{eq:implementer} with $D=D_p$.
For $p=2$ this is an example on a separable Hilbert space with a
real-analytic implementer away from zero and $\Lip(\Psi_2)\le6$.
\end{corollary}

\begin{proof}
Apply Theorem~\ref{thm:implementation} to~\eqref{eq:root} and use
Lemma~\ref{lem:separation}. The cocycle--derivation correspondence
from the introduction gives the assertions about $d_p$.
\end{proof}

The Hilbert case answers~\cite[Problem~3.5]{CFR}. The classical
references establish the tree input, whereas the Lipschitz-inner
conclusion here comes from Theorem~\ref{thm:implementation}.

\section{Quantitative scalarization and equivariant projections}
\label{sec:projections}

All spaces in the remainder of the paper are real. By a projection
$P\colon\Lipzero(X)\to X^*$ we mean a bounded linear map with
$P|_{X^*}=I$. For $V\in\Isom(X)$ define its equivariance defect by
\begin{equation}\label{eq:defect}
 \Delta_V(P)f=P(f\circ V^{-1})-(Pf)\circ V^{-1}.
\end{equation}
Its norm is the operator norm from $\Lipzero(X)$ to $X^*$.
Write $\Lipzero(X,X)$ for the Lipschitz maps $X\to X$ vanishing at
zero, with norm $\Lip(F)$.

\begin{lemma}\label{lem:scalarization}
Let $X$ be reflexive and let $P\colon\Lipzero(X)\to X^*$ be a
projection. There is a bounded linear map
$\mathcal L_P\colon\Lipzero(X,X)\to\B(X)$ satisfying
\begin{equation}\label{eq:scalarization}
 x^*(\mathcal L_P(F)x)=\bigl(P(x^*\circ F)\bigr)(x)
 \qquad(x\in X,\ x^*\in X^*).
\end{equation}
It fixes $\B(X)$, has norm at most $\norm{P}$, and satisfies
\begin{equation}\label{eq:scalarization-defect}
 \norm{\mathcal L_P(VFV^{-1})-V\mathcal L_P(F)V^{-1}}
 \le\Lip(F)\norm{\Delta_V(P)}.
\end{equation}
In particular, it preserves equivariance whenever $P$ does.
\end{lemma}

\begin{proof}
For fixed $F$ and $x$, the right-hand side of~\eqref{eq:scalarization}
defines an element of $X^{**}$ of norm at most
$\norm{P}\Lip(F)\norm{x}$. Reflexivity defines
$\mathcal L_P(F)x\in X$. The same formula proves linearity in $F$
and $x$, the norm bound, and $\mathcal L_P(B)=B$ for $B\in\B(X)$.
Using $V^*x^*=x^*\circ V$ and \eqref{eq:scalarization}, we obtain
\begin{align*}
 &x^*\bigl(\mathcal L_P(VFV^{-1})x
           -V\mathcal L_P(F)V^{-1}x\bigr)\\
 &\qquad=\bigl[\Delta_V(P)((V^*x^*)\circ F)\bigr](x).
\end{align*}
Taking suprema over the unit balls of $X$ and $X^*$ gives
\eqref{eq:scalarization-defect}.
\end{proof}

\begin{theorem}\label{thm:projection}
Let $1<p<\infty$, set $X_p=\ell_p(\F_\infty;\R)$, and let $U$ be
its regular representation. Every bounded projection
$P\colon\Lipzero(X_p)\to X_p^*$ satisfies
\begin{equation}\label{eq:defect-lower}
 \liminf_{n\to\infty}\norm{\Delta_{U_{a_n}}(P)}
 \ge\frac{1}{2c_p},
\end{equation}
where $c_p$ is defined in~\eqref{eq:cp}. In particular, the bound is
$1/6$ when $p=2$ and is independent of $\norm{P}$.

Consequently, no bounded projection is equivariant under $U(\F_\infty)$.
Real $\ell_p(\N)$ and $L_p[0,1]$ admit no bounded projection onto
their duals equivariant under their full linear isometry groups.
For $\ell_p$, already the full group of signed permutations rules out
such a projection and also any bounded equivariant linear lifting to
its Lipschitz-free space.
\end{theorem}

\begin{proof}
Let $\Psi_p$ be the implementer in Corollary~\ref{cor:derivation} and
put $A=\mathcal L_P(\Psi_p)$. Since $D_p(g)$ is linear and
$D_p(g)=\Psi_p-U_g\Psi_pU_g^{-1}$, Lemma~\ref{lem:scalarization} gives
\[
 \norm{D_p(g)-A+U_gAU_g^{-1}}
 \le\Lip(\Psi_p)\norm{\Delta_{U_g}(P)}
 \le2c_p\norm{\Delta_{U_g}(P)}.
\]
Lemma~\ref{lem:separation} proves~\eqref{eq:defect-lower}.
Relabeling the coordinates by $\N$ gives the projection assertion for
$\ell_p(\N)$, since the regular action consists of basis permutations.
If $\ell_p(\N)$ admitted a bounded linear lifting equivariant under all
signed permutations, its adjoint would be a projection equivariant under
the same group by~\cite[Observation~11]{FKP}.

For the projection assertion on $L_p[0,1]$, use the isometric identification
\[
 L_p[0,1]\cong Z:=\ell_p(\F_\infty;L_p[0,1]),
\]
obtained by partitioning $[0,1]$ into countably many intervals and
rescaling each restriction. Let $V_h$ permute the outer coordinates
of $Z$ by left translation. The maps
\[
 (Ja)(g)(t)=a(g),
 \qquad (Rz)(g)=\int_0^1 z(g)(t)\,dt
\]
are contractions $J\colon X_p\to Z$, $R\colon Z\to X_p$ with
$RJ=I$, $JU_h=V_hJ$, and $RV_h=U_hR$.
Given an equivariant projection $P_Z\colon\Lipzero(Z)\to Z^*$,
define $P_X\colon\Lipzero(X_p)\to X_p^*$ by
\[
 P_X f \coloneqq \bigl(P_Z(f\circ R)\bigr)\circ J
 \qquad (f\in\Lipzero(X_p)).
\]
This is a bounded projection onto $X_p^*$, and the intertwining
identities give
$P_X(f\circ U_h^{-1})=(P_Xf)\circ U_h^{-1}$, contradicting
\eqref{eq:defect-lower}. A projection on $L_p[0,1]$ equivariant under
all linear isometries would transport to such a $P_Z$.
\end{proof}

This answers the
symmetric-basis part of \cite[Question~27]{FKP}; the K\"othe-space
part is treated in Proposition~\ref{prop:atomless-signs}.

\section{Equivariant liftings and projections on
  \texorpdfstring{$\ell_1$}{ell-1} and atomless
  \texorpdfstring{$L_p$}{L-p} spaces}
\label{sec:endpoint}

We use the standard notation $\delta_X\colon X\to\mathcal F(X)$ for
the canonical embedding and $\beta_X\colon\mathcal F(X)\to X$ for
the barycenter map. A linear isometry $V$ induces
$\widetilde V\delta_X(x)=\delta_X(Vx)$; see~\cite{FKP}.
The elementary one-dimensional symmetrization in~\cite[Section~2]{FKP}
extends coordinatewise to $\ell_1$ as follows.

\begin{proposition}\label{prop:endpoint}
For real $X=\ell_1(\N)$ the map
\begin{equation}\label{eq:endpoint-lifting}
 Tx=\frac12\sum_{n=1}^{\infty}
       x_n\bigl(\delta_X(e_n)-\delta_X(-e_n)\bigr)
\end{equation}
is an isometric linear right inverse of $\beta_X$, equivariant under
every surjective linear isometry of $X$. Its adjoint is the norm-one
equivariant projection
\begin{equation}\label{eq:endpoint-projection}
 (P_1f)_n=\frac{f(e_n)-f(-e_n)}2.
\end{equation}
\end{proposition}

\begin{proof}
The molecules $m_n=(\delta_X(e_n)-\delta_X(-e_n))/2$ have norm one,
so~\eqref{eq:endpoint-lifting} defines a contraction, and
$\beta_Xm_n=e_n$ gives $\beta_XT=I$. Since $\beta_X$ is contractive,
$T$ is isometric. By the standard isometry classification
\cite[Theorem~3.1]{Lamperti}, every surjective real $\ell_1$ linear isometry
has the form $Ve_n=\varepsilon_ne_{\sigma(n)}$, with
$\varepsilon_n\in\{-1,1\}$ and $\sigma$ a permutation. Then
$\widetilde Vm_n=\varepsilon_nm_{\sigma(n)}$, whence
$\widetilde VT=TV$. The adjoint is~\eqref{eq:endpoint-projection}
and has the asserted properties by~\cite[Observation~11]{FKP}.
\end{proof}

Let $\mu$ be Lebesgue probability measure on $\Omega=[0,1]$.
For a measurable sign $\varepsilon\colon\Omega\to\{-1,1\}$, let
$M_\varepsilon x=\varepsilon x$. On $\ell_1$ the coordinate molecules
in Proposition~\ref{prop:endpoint} give an equivariant lifting.
On $L_1(\mu)$ every dyadic cell can be split further, which gives the
following obstruction.

\begin{proposition}\label{prop:atomless-signs}
Let $X=L_p(\mu)$ over the reals, $1\le p<\infty$. There is no bounded
linear right inverse $T\colon X\to\mathcal F(X)$ of $\beta_X$ such that
$TM_\varepsilon=\widetilde{M_\varepsilon}T$ for every measurable sign
$\varepsilon$.
\end{proposition}

\begin{proof}
Let $\pi_n$ be the partition into $2^n$ dyadic intervals, $n\ge1$.
For $z\in X$ put
\[
 f_n(z)=\max_{B\in\pi_n}\int_B z\,d\mu
             +\min_{B\in\pi_n}\int_B z\,d\mu .
\]
Each cell integral has norm at most one, so $\Lip(f_n)\le2$ and $f_n(0)=0$.
Since $z\in L_1(\mu)$, absolute continuity of the integral gives
$\max_{B\in\pi_n}\int_B|z|\,d\mu\to0$. Thus $f_n\to0$ pointwise.
On bounded subsets of $\Lipzero(X)$, pointwise convergence implies
weak$^*$ convergence: the span of the evaluations $\delta_X(z)$ is
norm dense in $\mathcal F(X)$.

Fix $n$ and $A\in\pi_n$. Write $r_k$ for the dyadic Rademacher functions
and set $\varepsilon_k=\mathbf1_A+r_k\mathbf1_{\Omega\setminus A}$.
Fix $z\in X$. To compute $f_n(M_{\varepsilon_k}z)$, consider the
integral of $M_{\varepsilon_k}z=\varepsilon_k z$ over each cell
$B\in\pi_n$. Since $\varepsilon_k=1$ on $A$ and $\varepsilon_k=r_k$
on $\Omega\setminus A$, we have
\[
 \int_B M_{\varepsilon_k}z\,d\mu
 =
 \begin{cases}
   \displaystyle\int_A z\,d\mu, & B=A,\\[4pt]
   \displaystyle\int_B r_k z\,d\mu, & B\ne A.
 \end{cases}
\]
For each $B\ne A$, the second integral tends to zero as $k\to\infty$.
Indeed, $\mathbf1_B z$ can be approximated in $L_1$ by dyadic step
functions, and for each such step function $s$ we have
$\int_\Omega r_k s\,d\mu=0$ for all sufficiently large $k$.

Put $a=\int_A z\,d\mu$. Since $\pi_n$ is finite, the maximum and
minimum of the cell integrals converge to the maximum and minimum
of their respective limits. The limit is $a$ for $B=A$ and zero
for every $B\ne A$. Since $n\ge1$, there is at least one cell
distinct from $A$. Hence
\[
 \lim_{k\to\infty} f_n(M_{\varepsilon_k}z)
 =\max\{a,0\}+\min\{a,0\}
 =a
 =\int_A z\,d\mu.
\]
It follows that
\[
 f_n\circ M_{\varepsilon_k}\ \xrightarrow[k\to\infty]{w^*}\ \ell_A,
 \qquad \ell_A(z)=\int_A z\,d\mu .
\]
Suppose that $T\colon X\to\mathcal F(X)$ is a bounded linear right
inverse of $\beta_X$ and that $T M_\varepsilon=\widetilde M_\varepsilon T$
for every measurable sign $\varepsilon$.
Since $\varepsilon_k=1$ on $A$ and $\mathbf1_A=0$ outside $A$, we have
$M_{\varepsilon_k}\mathbf1_A=\varepsilon_k\mathbf1_A=\mathbf1_A$.
Equivariance of $T$ therefore gives, for every $k$,
\[
 \widetilde M_{\varepsilon_k}(T\mathbf1_A)
 =T(M_{\varepsilon_k}\mathbf1_A)
 =T\mathbf1_A.
\]

Recall that for $\nu\in\mathcal F(X)$ and $f\in\Lipzero(X)$,
\[
 \langle \widetilde M_{\varepsilon_k}\nu,f\rangle
 =\langle \nu,f\circ M_{\varepsilon_k}\rangle.
\]
Indeed, for $\nu=\delta_X(z)$ both sides equal $f(M_{\varepsilon_k}z)$,
and the identity extends to $\mathcal F(X)$ by linearity and continuity.
Applying it with $\nu=T\mathbf1_A$ and $f=f_n$, we obtain
\[
 \langle T\mathbf1_A,f_n\rangle
 =\langle \widetilde M_{\varepsilon_k}(T\mathbf1_A),f_n\rangle
 =\langle T\mathbf1_A,f_n\circ M_{\varepsilon_k}\rangle
 \qquad\text{for every }k.
\]
The left-hand side is independent of $k$. On the right-hand side,
$f_n\circ M_{\varepsilon_k}$ converges weak$^*$ to $\ell_A$ in
$\Lipzero(X)=\mathcal F(X)^*$. Testing this convergence against the
fixed vector $T\mathbf1_A\in\mathcal F(X)$ gives
\[
 \langle T\mathbf1_A,f_n\rangle
 =\lim_{k\to\infty}\langle T\mathbf1_A,f_n\circ M_{\varepsilon_k}\rangle
 =\langle T\mathbf1_A,\ell_A\rangle.
\]

Finally, $\ell_A$ is a bounded linear functional on $X$. For every
$x^*\in X^*$, viewed as an element of $\Lipzero(X)$, the barycenter
map satisfies $\langle\nu,x^*\rangle=x^*(\beta_X\nu)$.
Using this identity with $x^*=\ell_A$ and then using $\beta_X T=I_X$,
we conclude that
\[
 \langle T\mathbf1_A,\ell_A\rangle
 =\ell_A\bigl(\beta_X(T\mathbf1_A)\bigr)
 =\ell_A(\mathbf1_A)
 =\int_A \mathbf1_A\,d\mu
 =\mu(A).
\]
Summing over $A\in\pi_n$ gives $\langle T\mathbf1_\Omega,f_n\rangle=1$
for every $n$, contrary to $f_n\xrightarrow{w^*}0$.
\end{proof}

Since each $M_\varepsilon$ belongs to $\Isom(X)$,
Proposition~\ref{prop:atomless-signs} rules out a bounded linear right
inverse of $\beta_X$ equivariant under the full linear isometry group
of $X=L_p[0,1]$ for every $1\le p<\infty$.

The obstruction for the sign group answers the K\"othe-space part of
\cite[Question~27]{FKP} negatively. For this same sign group a dual
equivariant projection does exist by \cite[Proposition~28(a)]{FKP},
since the group is abelian.

Let $(S,\nu)$ be a standard atomless probability space, and let $m$
be a bounded real linear functional on $L_\infty(S^2,\nu\otimes\nu)$
that is invariant under $K\mapsto K\circ(\tau\times\tau)$ for every
$\nu$-preserving automorphism $\tau$ of $S$. We may identify $(S,\nu)$
modulo null sets with the fair Bernoulli space $\{-1,1\}^{\mathbb F_2}$,
where $\mathbb F_2$ is the free group on two generators. Each shift
preserves $\nu$, so $m$ is invariant under the diagonal shift on $S^2$.
This is the Bernoulli shift with base $\{-1,1\}^2$ and uniform base
measure. For this action, integration against $\nu\otimes\nu$ is the
unique invariant mean
\cite[proof of Theorem~2.4, pp.~227--228]{Schmidt1981}.
By uniqueness of the Jordan decomposition, the positive and negative
parts of $m$ are each invariant under this action. Each nonzero part
can therefore be normalized to an invariant mean, yielding the
following lemma.

\begin{lemma}\label{lem:atomless-diagonal}
Let $(S,\nu)$ be a standard atomless probability space. Every bounded
real linear functional $m$ on $L_\infty(S^2,\nu\otimes\nu)$ invariant
under $K\mapsto K\circ(\tau\times\tau)$ for all $\nu$-preserving
automorphisms $\tau$ satisfies
\[
 m(K)=m(\mathbf 1)\int_{S^2} K\,d(\nu\otimes\nu)
 \qquad\bigl(K\in L_\infty(S^2,\nu\otimes\nu)\bigr).
\]
\end{lemma}

We call an automorphism $\tau$ of $(\Omega,\mu)$
\emph{measure-class preserving} if
\[
 \mu(A)=0 \quad\Longleftrightarrow\quad \mu(\tau^{-1}(A))=0
\]
for every measurable set $A\subseteq\Omega$. Here automorphisms are
understood modulo null sets and have measurable inverses.

\begin{theorem}\label{thm:atomless-dual-endpoint}
On real $X=L_1[0,1]$ there is no bounded projection
$P\colon\Lipzero(X)\to X^*=L_\infty[0,1]$ equivariant under all
positive surjective linear isometries of $X$.
\end{theorem}

\begin{proof}
Suppose such a $P$ exists. Let $\Omega=[0,1]$ with Lebesgue measure $\mu$, and write
$X=L_1(\Omega,\mu;\mathbb R)$. For each nonzero $x\in X$, define
$H(x)\in L_1(\Omega^2,\mu\otimes\mu)$ by
\[
 H(x)(s,t)\coloneqq \frac{x(s)\,|x(t)|}{\|x\|_1}
 \qquad\text{for almost every }(s,t)\in\Omega^2.
\]
Set $H(0)=0$. For each $K\in L_\infty(\Omega^2,\mu\otimes\mu)$,
define $f_K\colon X\to\mathbb R$ by
\[
 f_K(x)\coloneqq
 \int_{\Omega^2} K(s,t)\,H(x)(s,t)\,d(\mu\otimes\mu)(s,t).
\]
The map $H$ is $3$-Lipschitz. Indeed,
if $r=\|x\|_1\ge s=\|y\|_1>0$, then
\[
 \|H(x)-H(y)\|_1
 \le \|x-y\|_1+s\big\||x|/r-|y|/s\big\|_1
 \le \|x-y\|_1+(s/r)\big(\|x-y\|_1+r-s\big).
\]
The case $y=0$ follows from $\|H(x)\|_1=\|x\|_1$. For every $K\in L_\infty(\Omega^2)$ and $x,y\in X$, we therefore have
\[
 \begin{aligned}
 |f_K(x)-f_K(y)|
 &\le \|K\|_\infty\,\|H(x)-H(y)\|_1\\
 &\le 3\|K\|_\infty\,\|x-y\|_1.
 \end{aligned}
\]
Since $f_K(0)=0$, it follows that $f_K\in\Lipzero(X)$, so we may
apply $P$ to $f_K$. Define
\[
 Q\colon L_\infty(\Omega^2)\to L_\infty(\Omega),
 \qquad QK\coloneqq P(f_K).
\]
The map $K\mapsto f_K$ is linear by linearity of the integral.
Since $P$ is linear, so is $Q$, and
\[
 \|QK\|_\infty
 \le \|P\|\,\Lip(f_K)
 \le 3\|P\|\,\|K\|_\infty.
\]

Now take $K=\mathbf1_{\Omega^2}$. For $x\ne0$, Fubini's theorem gives
\[
 f_{\mathbf1_{\Omega^2}}(x)
 =\frac{1}{\|x\|_1}
   \left(\int_\Omega x\,d\mu\right)
   \left(\int_\Omega |x|\,d\mu\right)
 =\int_\Omega x\,d\mu.
\]
The same equality holds at $x=0$. Thus $f_{\mathbf1_{\Omega^2}}$
is the linear functional on $X$ represented by
$\mathbf1_\Omega\in L_\infty(\Omega)$. Since $P$ fixes every
element of $X^*$, we obtain
\[
 Q(\mathbf1_{\Omega^2})=\mathbf1_\Omega.
\]

Let $\tau$ be a measure-class preserving automorphism of $\Omega$.
For $x\in L_1(\Omega,\mu;\mathbb R)$, let $x\mu$ denote the finite
signed measure given by $(x\mu)(B)=\int_B x\,d\mu$. Its pushforward
under $\tau$ is the finite signed measure defined by
\[
 \bigl(\tau_*(x\mu)\bigr)(A)
 \coloneqq (x\mu)(\tau^{-1}(A))
 =\int_{\tau^{-1}(A)}x\,d\mu
\]
for every measurable $A\subseteq\Omega$. If $\mu(A)=0$, then
$\mu(\tau^{-1}(A))=0$ because $\tau$ preserves the measure class.
Hence $\tau_*(x\mu)$ is absolutely continuous with respect to $\mu$.
By the Radon--Nikodym theorem, there is a unique element
$V_\tau x\in L_1(\Omega,\mu;\mathbb R)$ such that
\[
 \int_A V_\tau x\,d\mu=\int_{\tau^{-1}(A)}x\,d\mu
 \qquad\text{for every measurable }A\subseteq\Omega.
\]
Equivalently, $V_\tau x=d\bigl(\tau_*(x\mu)\bigr)/d\mu$.

To see that $V_\tau$ is a positive surjective linear isometry, write
$J_\tau=d(\tau_*\mu)/d\mu$. The change-of-variables formula gives
\[
 \int_{\tau^{-1}(A)}x\,d\mu
 =\int_A (x\circ\tau^{-1})\,d(\tau_*\mu)
 =\int_A (x\circ\tau^{-1})J_\tau\,d\mu.
\]
By uniqueness of the Radon--Nikodym derivative,
$V_\tau x=(x\circ\tau^{-1})J_\tau$ almost everywhere.
This formula gives linearity and positivity, as well as
\[
 \|V_\tau x\|_1
 =\int_\Omega |x\circ\tau^{-1}|\,d(\tau_*\mu)
 =\int_\Omega |x|\,d\mu
 =\|x\|_1.
\]
Finally, pushing a measure forward first by $\tau$ and then by
$\tau^{-1}$ recovers the original measure. Thus
$V_\tau^{-1}=V_{\tau^{-1}}$, which gives surjectivity. The formula
$V_\tau x=(x\circ\tau^{-1})J_\tau$ gives
$|V_\tau x|=(|x|\circ\tau^{-1})J_\tau$. For $x\ne0$, the isometry
property $\|V_\tau x\|_1=\|x\|_1$ therefore yields
\[
 \begin{aligned}
 H(V_\tau x)(s,t)
 &=\frac{x(\tau^{-1}s)\,|x(\tau^{-1}t)|}{\|x\|_1}
      J_\tau(s)J_\tau(t)\\
 &=H(x)(\tau^{-1}s,\tau^{-1}t)\,J_\tau(s)J_\tau(t)
 \end{aligned}
\]
for almost every $(s,t)\in\Omega^2$. The last identity also holds
for $x=0$, since $H(0)=0$.

By the definition of the pushforward measure,
\[
 \int_\Omega a(s)J_\tau(s)\,d\mu(s)
 =\int_\Omega a(\tau u)\,d\mu(u)
 \qquad\bigl(a\in L_1(\Omega,\tau_*\mu)\bigr).
\]
Applying this identity in each variable gives
\[
 \begin{aligned}
 f_K(V_\tau x)
 &=\int_{\Omega^2} K(s,t)\,H(x)(\tau^{-1}s,\tau^{-1}t)\,
       J_\tau(s)J_\tau(t)\,d\mu(s)\,d\mu(t)\\
 &=\int_{\Omega^2} K(\tau u,\tau v)\,H(x)(u,v)\,d\mu(u)\,d\mu(v)\\
 &=f_{K\circ(\tau\times\tau)}(x).
 \end{aligned}
\]

For $b\in L_\infty(\Omega)$, denote the functional it represents by
$\ell_b(x)=\int_\Omega bx\,d\mu$. The same change of variables gives
\[
 (\ell_b\circ V_\tau)(x)
 =\int_\Omega b(s)x(\tau^{-1}s)J_\tau(s)\,d\mu(s)
 =\int_\Omega b(\tau u)x(u)\,d\mu(u)
 =\ell_{b\circ\tau}(x).
\]
Recall that $QK$ is the $L_\infty$ function representing $P(f_K)$,
so $P(f_K)=\ell_{QK}$. Since $V_\tau^{-1}$ is also a positive
surjective linear isometry, equivariance of $P$ gives
$P(f_K\circ V_\tau)=P(f_K)\circ V_\tau$. Combining these identities,
we obtain
\[
 \ell_{Q(K\circ(\tau\times\tau))}
 =P(f_{K\circ(\tau\times\tau)})
 =P(f_K\circ V_\tau)
 =\ell_{QK}\circ V_\tau
 =\ell_{(QK)\circ\tau}.
\]
Equality of these functionals gives equality of their representing
functions in $L_\infty(\Omega)$, namely
\[
 Q\bigl(K\circ(\tau\times\tau)\bigr)=(QK)\circ\tau .
\]
Let $\nu$ be any probability measure equivalent to $\mu$. The functional
$m_\nu(K)=\int QK\,d\nu$ is bounded and unital on $L_\infty(\Omega^2,\nu
\otimes\nu)$, since $\nu\otimes\nu$ and $\mu\otimes\mu$ have the same
null sets. Every $\nu$-preserving automorphism preserves the measure
class of $\mu$, so the preceding identity makes $m_\nu$ invariant under
its diagonal action. Lemma~\ref{lem:atomless-diagonal} gives
\[
 \int QK\,d\nu=\int_{\Omega^2}K\,d(\nu\otimes\nu).
\]
Take $A=[0,\tfrac12]$ and fix $K=\mathbf1_{A\times A}$. For every
probability measure $\nu$ equivalent to $\mu$, the preceding identity
gives
\begin{equation}\label{eq:square-test}
 \int_\Omega QK\,d\nu
 =\int_{\Omega^2}\mathbf1_{A\times A}\,d(\nu\otimes\nu)
 =(\nu\otimes\nu)(A\times A)
 =\nu(A)^2.
\end{equation}

Let $u=\mathbf1_A-\mathbf1_{\Omega\setminus A}$ and define
$d\nu_\pm=(1\pm u/2)\,d\mu$. The density of $\nu_+$ is $3/2$ on $A$
and $1/2$ on $\Omega\setminus A$, while the density of $\nu_-$ is
$1/2$ on $A$ and $3/2$ on $\Omega\setminus A$. Since both sets have
$\mu$-measure $1/2$, both densities integrate to one and are strictly
positive. Thus $\nu_+$ and $\nu_-$ are probability measures
equivalent to $\mu$, with
\[
 \nu_+(A)=\frac32\cdot\frac12=\frac34,
 \qquad
 \nu_-(A)=\frac12\cdot\frac12=\frac14.
\]
Moreover, the average of their densities is
$\tfrac12(1+u/2)+\tfrac12(1-u/2)=1$, so
$\mu=\tfrac12(\nu_++\nu_-)$.

We now apply \eqref{eq:square-test} to these three measures, keeping
$K$ fixed throughout. We obtain
\[
 \begin{aligned}
 \frac14
 &=\mu(A)^2
 &&\text{since $\mu(A)=1/2$}\\
 &=\int_\Omega QK\,d\mu
 &&\text{by \eqref{eq:square-test} for $\nu=\mu$}\\
 &=\frac12\left(
      \int_\Omega QK\,d\nu_+ + \int_\Omega QK\,d\nu_-
    \right)
 &&\text{since $\mu=(\nu_++\nu_-)/2$}\\
 &=\frac12\bigl(\nu_+(A)^2+\nu_-(A)^2\bigr)
 &&\text{by \eqref{eq:square-test} for $\nu_+$ and $\nu_-$}\\
 &=\frac12\left(\frac{9}{16}+\frac{1}{16}\right)
 =\frac{5}{16}.
 \end{aligned}
\]
This contradiction completes the proof.
\end{proof}

\begin{corollary}
For $1\le p<\infty$, real $\ell_p(\mathbb N)$ has the dual lifting
property equivariantly under its full linear isometry group exactly when
$p=1$. Real $L_p[0,1]$ fails this property for every $1\le p<\infty$.
\end{corollary}

\begin{proof}
Combine Theorem~\ref{thm:projection}, Proposition~\ref{prop:endpoint}
and Theorem~\ref{thm:atomless-dual-endpoint}. This gives the full
classification asked for in \cite[Question~31]{FKP}.
\end{proof}

\section*{Acknowledgments}
The author used OpenAI's GPT-6 Astra to assist with mathematical exploration,
the development and checking of proofs, and the presentation of arguments. The author takes full responsibility for the mathematical content and any
remaining errors.

\end{document}